\documentclass[11pt,reqno]{amsart}
\usepackage[a4paper,hmargin=26mm,vmargin=25.25mm,headsep=17pt]{geometry}
\usepackage{amsmath,amssymb,microtype,xcolor}
\definecolor{ink}{RGB}{25,64,102}
\usepackage[colorlinks,allcolors=ink,bookmarksnumbered=true]{hyperref}
\hypersetup{pdftitle={Boundary analyticity and the Dirichlet spectrum of strictly convex plane domains}}
\newtheorem{theorem}{Theorem}
\newtheorem{proposition}[theorem]{Proposition}
\newtheorem{lemma}[theorem]{Lemma}
\newcommand{\R}{\mathbb R}
\newcommand{\Z}{\mathbb Z}
\newcommand{\T}{\mathbb T}
\newcommand{\dd}{\,\mathrm d}
\newcommand{\ii}{\mathrm i}
\newcommand{\av}[1]{\langle #1\rangle}
\newcommand{\wh}{\widehat}
\newcommand{\norm}[1]{\lVert #1\rVert}
\newcommand{\dist}{\operatorname{dist}}
\newcommand{\e}{\mathrm e}
\newcommand{\DOI}[2]{\href{https://doi.org/#1}{\emph{#2}}}
\allowdisplaybreaks[1]
\begin{document}
\title[Boundary analyticity and the Dirichlet spectrum]
{Boundary analyticity and the Dirichlet spectrum\\of strictly convex plane domains}
\author{Junbiao Zhou}
\address{Mathematical Science Research Center of Mathematics, Chongqing University
of Technology, Chongqing, 400054, China. }
\email{junbiao@stu.cqut.edu.cn}

\begin{abstract}
We prove that real analyticity of the boundary is preserved under
Dirichlet isospectrality among smooth bounded strictly convex plane
domains. 
\end{abstract}
\maketitle
\setlength{\abovedisplayskip}{6.8pt plus 2pt minus 2pt}
\setlength{\belowdisplayskip}{\abovedisplayskip}
\setlength{\belowdisplayshortskip}{4pt plus 2pt minus 1pt}

\section{Introduction}

Zelditch posed the problem of detecting real analyticity from the
spectrum in \cite[Problem~4.4, p.~420]{Z04}. We consider the planar
version \cite[Problem~7, p.~17]{Z} for strictly convex domains.

Throughout this paper, a domain is called \emph{strictly convex} if
it is convex and the curvature of its boundary is everywhere positive.
Smoothness is understood in the $C^\infty$ sense.

\begin{theorem}\label{thm:main}
Let $\Omega_1,\Omega_2\subset\R^2$ be bounded strictly convex domains
with smooth boundaries. If $\Omega_1$ and $\Omega_2$ are Dirichlet
isospectral and $\partial\Omega_1$ is real analytic, then
$\partial\Omega_2$ is real analytic.
\end{theorem}

Let $P=|\partial\Omega|$ and write $\kappa$ for the curvature as
a function of arclength $s$. For each $q\ge3$ let $L_q$ be the
length of any periodic billiard trajectory of winding number one
with $q$ reflections. As $q\to\infty$,
\begin{equation}\label{eq:length}
 P-L_q\sim\sum_{j\ge1}a_jq^{-2j},\qquad
 a_1=\frac1{24}\left(\int_{\partial\Omega}\kappa^{2/3}\dd s\right)^3 .
\end{equation}
The $a_j$ are independent of the choice of orbit
\cite[(1.11), Theorem~(5.15)]{MM}. For the Marvizi--Melrose invariants
$I_j$ we use the action $\mathcal J$ at level $\tau$ defined in
\eqref{eq:action}, with the normalization
\begin{equation}\label{eq:normalization}
 I_j=\mathcal J^{(j)}(0),\qquad
 \mathcal J(\tau)\sim P+\sum_{j\ge1}I_j\frac{\tau^j}{j!},
 \qquad I_1=-\frac12\int_{\partial\Omega}\kappa^{2/3}\dd s .
\end{equation}
See \cite[Theorem~1.3 and Definition~5.5]{V}. For every $n$ the
two lists $(a_1,\ldots,a_n)$ and $(I_1,\ldots,I_n)$ are algebraically
equivalent \cite[Theorem~(5.15)]{MM}. For the change of variables see
\eqref{eq:conversion} in Section~\ref{sec:action}.

\begin{proposition}\label{prop:spectral}
For smooth bounded strictly convex plane domains the
Marvizi--Melrose invariants are determined by the Dirichlet spectrum.
\end{proposition}

Marvizi and Melrose assumed that lengths of higher winding number
do not accumulate at $P$ from below \cite[(7.1) and Theorem~(7.4)]{MM}.
In Section~\ref{sec:spectral} we avoid coincidences by discarding
only $o(Q)$ indices in $[Q,2Q]$.

For analyticity, only the rate of growth of the $I_j$ matters.

\begin{theorem}\label{thm:growth}
Let $\Omega$ be a smooth bounded strictly convex plane domain.
Then $\partial\Omega$ is real analytic if and only if, for some $C>0$,
\begin{equation}\label{eq:growth}
 |I_j|\le C^{j+1}(j!)^3\qquad (j\ge1).
\end{equation}
\end{theorem}

Equivalently, $|I_j|/j!\le C_1^{j+1}(2j)!$. For a related conjecture
on the $a_j$, see \cite[Conjecture~1]{MRT}.

\begin{proof}[Proof of Theorem~\ref{thm:main}]
By Proposition~\ref{prop:spectral}, $I_j(\Omega_1)=I_j(\Omega_2)$
for every $j$. Thus \eqref{eq:growth} holds for both domains
or for neither. We conclude by Theorem~\ref{thm:growth}.
\end{proof}

For $j\ge2$ the highest derivative of curvature in $I_j$ occurs
quadratically \cite[Theorem~1.3]{V}. In Sections~\ref{sec:estimates}
and~\ref{sec:factorial} we bound the remainder uniformly in $j$ by
counting the poles of the Fourier multipliers in \eqref{eq:inverse}.

\section{Lengths near the perimeter}\label{sec:spectral}

\begin{proof}[Proof of Proposition~\ref{prop:spectral}]
Let $\lambda_\nu$ be the Dirichlet eigenvalues of $-\Delta$, counted
with multiplicity. From the heat trace expansion
\[
 \sum_\nu \e^{-t\lambda_\nu}
 =\frac{|\Omega|}{4\pi t}-\frac{P}{8\sqrt{\pi t}}+O(1)
 \qquad(t\downarrow0)
\]
we recover the common perimeter $P$ \cite[(1.4)--(1.5)]{MM}.

For a periodic orbit $\gamma$ with successive vertices
$z_1,\ldots,z_p,z_{p+1}=z_1$, let $d_i$ be the counterclockwise
arclength from $z_i$ to $z_{i+1}$. Put $p(\gamma)=p$, counting reflections
with multiplicity on iterates.
The length and winding number are
\[
 L(\gamma)=\sum_{i=1}^p |z_{i+1}-z_i|,\qquad
 m_+=P^{-1}\sum_{i=1}^p d_i,\qquad m(\gamma)=\min\{m_+,p-m_+\}.
\]
Thus the winding number is independent of orientation \cite[(5.6)]{MM}.
For each domain put
\[
 \mathcal L_{m,p}=\{L(\gamma):m(\gamma)=m,\ p(\gamma)=p\},\quad
 J_q=[t_q,T_q]=[\min\mathcal L_{1,q},\max\mathcal L_{1,q}].
\]
For every $M>0$, as $q\to\infty$,
\begin{equation}\label{eq:gap}
 |J_q|=O(q^{-M}),\qquad t_{q+1}-T_q\sim 2a_1q^{-3}
\end{equation}
by \cite[(5.14), (5.16)--(5.17)]{MM}. In particular the intervals
are eventually disjoint.

Below the perimeter the Poisson relation for the common wave trace is
\begin{equation}\label{eq:poisson}
 W(t)=\sum_\nu\e^{\ii t\sqrt{\lambda_\nu}},\qquad
 \operatorname{sing\,supp} W\cap(0,P)
 \subseteq\bigcup_{m,p}\mathcal L_{m,p}.
\end{equation}
See Andersson and Melrose \cite[Theorem~(0.5)]{AM} and
\cite[(1.9) and (6.2)]{MM}. For cancellations to any prescribed finite order see \cite[Theorem~1.1]{KV}.
We need the reverse implication only at $T_q$. For all large $q$,
\begin{equation}\label{eq:endpoint-time}
 \dist\left(J_q,\bigcup_{m\ge2,\,p}\mathcal L_{m,p}\right)>0
 \quad\Longrightarrow\quad T_q\in\operatorname{sing\,supp}W .
\end{equation}
For \eqref{eq:endpoint-time} see \cite[Theorem~(6.4), (6.5)]{MM}.
The isolation of $J_q$ is used locally in time \cite[pp.~494--495]{MM}.
For the corrected symbol order in the trace formula see
\cite[Theorem~5.1 and Remark~5.2]{HZ} and \cite[Theorem~1.3]{VW}.

In $[3P/4,P)$ the winding numbers are bounded
\cite[proof of Proposition~(7.2)]{MM}. For fixed $m$,
$L(\gamma)=mP+o(1)$ as $p\to\infty$ \cite[(5.10)]{MM}.
We may therefore choose $N$ common to both domains so that
$m(\gamma)=1$ whenever $3P/4\le L(\gamma)<P$ and $p(\gamma)>N$.

Writing superscripts for the two domains, we collect the lengths
of orbits with at most $N$ reflections in
\[
 K=[3P/4,P]\cap\bigcup_{i=1,2}\ \bigcup_{p\le N,\,m}
                   \mathcal L^{(i)}_{m,p}.
\]
For each $p\le N$ the corresponding set of configurations is compact
and disjoint from the adjacent diagonals. Indeed, in the limit of a vanishing
chord the next chord would be tangent and hence of length zero by
strict convexity. After $p$ steps the total length would be zero,
contrary to the lower bound $3P/4$.

By the reflection law, the configurations with lengths in $K$ are critical points of
\[
 \Phi_p(z_1,\ldots,z_p)=\sum_{i=1}^p |z_{i+1}-z_i|,
 \qquad z_i\in\partial\Omega,\quad z_{p+1}=z_1 .
\]
By Sard's theorem, $K$ is a null set \cite[Lemma~5.2]{Pop}.
We need a count at the scale of the gaps in \eqref{eq:gap}.
Let $N_\epsilon(K)$ be the least number of intervals of length
$\epsilon$ covering $K$.

On any closed coordinate ball away from the diagonals the critical
values of $\Phi_p$ have upper box dimension at most $p/k$ for every
integer $k\ge1$, by Yomdin's theorem \cite{Y83} in the form of
\cite[Theorem~9.3, $\nu=0$]{YC}. A finite cover suffices by compactness.
Letting $k\to\infty$, we obtain
\begin{equation}\label{eq:dimension}
 \overline{\dim}_{\mathrm B} K
   =\limsup_{\epsilon\downarrow0}
     \frac{\log\max\{1,N_\epsilon(K)\}}{\log(1/\epsilon)}=0 .
\end{equation}

Call $q$ admissible if $J_q^{(1)}\cap K=\varnothing$.
For $Q\le q\le 2Q$ the gaps in \eqref{eq:gap} are at least
$\delta Q^{-3}$ for some $\delta>0$. Fix $0<\xi<1/3$. By
\eqref{eq:dimension} we can cover $K$ by $O(Q^{3\xi})$ intervals of
length $\delta Q^{-3}/2$. Each of the $O(Q^{3\xi})$ intervals can
meet at most one $J_q^{(1)}$. Hence only $o(Q)$ indices are lost.

For large admissible $q$ the compact interval $J_q^{(1)}$ lies in
$(3P/4,P)$ at positive distance from $K$. Hence by
\eqref{eq:endpoint-time} the common wave trace is singular at
$T_q^{(1)}$. Applying \eqref{eq:poisson} on the second domain,
we find an orbit of length $T_q^{(1)}$. Since $T_q^{(1)}\notin K$,
its winding number is one. Denote its number of reflections by
$p(q)$. Then $p(q)\to\infty$ since $T_p^{(2)}<P$ for each fixed $p$
\cite[(5.9)]{MM}. By \eqref{eq:length},
\[
 a_1^{(1)}q^{-2}+O(q^{-4})
 =a_1^{(2)}p(q)^{-2}+O(p(q)^{-4}).
\]
We deduce first $p(q)\asymp q$ and then, by substitution,
\begin{equation}\label{eq:match}
 p(q)=\alpha q+O(q^{-1}),\qquad
 \alpha=\sqrt{a_1^{(2)}/a_1^{(1)}}.
\end{equation}
There are arbitrarily large consecutive admissible indices $q,q+1$,
since only $o(Q)$ indices were discarded. Along admissible pairs,
$p(q+1)-p(q)\to\alpha$ by \eqref{eq:match}. Thus $\alpha$ is an integer.
Interchanging the domains, we see that $1/\alpha$ is also an integer.
Hence $\alpha=1$ and $p(q)=q$ for all large admissible $q$.
By uniqueness in \eqref{eq:length} the $a_j$ agree at every order,
and so do the $I_j$ \cite[Theorem~(5.15)]{MM}.
\end{proof}

\section{The action of a short chord}\label{sec:action}

\subsection{Boundary coordinates and the action}
Let $\Gamma(s)$ be the counterclockwise arclength parametrization of
$\partial\Omega$ and $\phi$ a lift of its tangent angle, so that
$\Gamma_s=(\cos\phi,\sin\phi)$ and $\phi_s=\kappa$. Put $T=2\pi$ and
\begin{equation}\label{eq:coordinates}
 \begin{aligned}
 c_0&=\frac1T\int_0^P \kappa(v)^{2/3}\dd v,&
 x(s)&=\frac1{c_0}\int_0^s \kappa(v)^{2/3}\dd v,\\
 c&=c_0^3,&
 u(x)&=\log\big(c_0\kappa(s(x))^{1/3}\big).
 \end{aligned}
\end{equation}
In \eqref{eq:coordinates}, $x$ is Lazutkin's coordinate \cite[(1.3)]{L} rescaled to period
$T$, and $u$ is as in \cite[(2.4)]{O}. Writing
$\gamma(x)=\Gamma(s(x))$ and $\phi(x)$ for the tangent angle as a
function of $x$, we have
\begin{equation}\label{eq:speed}
 \phi_x=\e^u,\qquad \kappa(s(x))=c^{-1}\e^{3u},\qquad
 s_x=c\e^{-2u},\qquad
 \gamma_x=c\e^{-2u}(\cos\phi,\sin\phi).
\end{equation}
In particular, $\partial\Omega$ is real analytic if and only if $u$ is
real analytic. On $\T=\R/T\Z$ our conventions are
\[
 \av f=\frac1T\int_0^T f(x)\dd x,\qquad
 \norm f_2^2=\av{|f|^2},\qquad
 \wh f(k)=\av{f(x)\e^{-\ii kx}}\quad(k\in\Z).
\]

At a reflection let $\theta$ be the angle from the positive tangent
to the outgoing ray and set $\sigma=\cos\theta$. For successive
reflections $(s,\sigma)$ and $(s',\sigma')$ the generating function
and endpoint identities are
\begin{equation}\label{eq:gen}
 G(s,s')=-|\Gamma(s')-\Gamma(s)|,\qquad
 \sigma=\partial_1G(s,s'),\qquad \sigma'=-\partial_2G(s,s').
\end{equation}
See \cite[Sect.~3.1, (4)--(5)]{V}. Near $\sigma=1$ there is a smooth
interpolating Hamiltonian $z$ with
\[
 z(s,1)=0,\qquad z_\sigma(s,1)<0,\qquad
 X_z=z_\sigma\partial_s-z_s\partial_\sigma .
\]
On $z=\tau$ the forward billiard map $\mathcal B$ is given by
\begin{equation}\label{eq:flow}
 \mathcal B(s,\sigma)=\exp(-\sqrt\tau\, X_z)(s,\sigma)+O(\tau^M)
 \qquad\text{for every }M>0 .
\end{equation}
For \eqref{eq:flow} see Marvizi and Melrose \cite[Theorem~(3.2)]{MM}
and Vig \cite[Theorem~5.1, (18)]{V}.

Write the level as $z(s,\sigma_\tau(s))=\tau$, with $\sigma_0=1$.
We orient the graph by increasing $s$ and use the action
\begin{equation}\label{eq:action}
 \mathcal J(\tau)=\int_0^P\sigma_\tau(s)\dd s,\qquad
 \mathcal J'(\tau)=\int_0^P\frac{\dd s}{z_\sigma(s,\sigma_\tau(s))}.
\end{equation}
In \eqref{eq:action} we used $\partial_\tau\sigma_\tau=1/z_\sigma$.
Since $\dd s/z_\sigma$ is dual to $X_z$ along the level, in Vig's
notation
\[
 I(\tau)=\mathcal J'(\tau),\qquad
 I_j=\left.\frac{\mathrm d^{\,j-1}}{\mathrm d\tau^{j-1}} I(\tau)\right|_{\tau=0}
    =\mathcal J^{(j)}(0) \quad(j\ge1).
\]
See \cite[Definition~5.5 and Proposition~5.7]{V}.

\subsection{The chord and the level graph}
For $y>x$ close to $x$, let $D$ be the excess of arclength over
chord length, divided by $c$. Thus
\begin{equation}\label{eq:defD}
 \begin{aligned}
 D(x,y)&=c^{-1}\big(s(y)-s(x)-|\gamma(y)-\gamma(x)|\big)\\
       &=\int_x^y\e^{-2u(v)}\dd v-
           \left|\int_x^y\e^{-2u(v)+\ii\phi(v)}\dd v\right|.
 \end{aligned}
\end{equation}
Extend $D$ across the diagonal by antisymmetry. The extension is
smooth, with
\begin{equation}\label{eq:cubic}
 D(x,x+l)=l^3/24+O(l^5).
\end{equation}
For \eqref{eq:defD}--\eqref{eq:cubic} see \cite[(5.8)]{O}, with $D=\mathcal D$.

For $h>0$ write the level graph in the $x$ coordinate as
\begin{equation}\label{eq:rho}
 \tau=\frac{c^{2/3}h^2}{4},\qquad
 \rho(x,h)=\frac{s_x}{c}\big(1-\sigma_\tau(s(x))\big).
\end{equation}
The function $\rho$ is smooth in $h^2$ and $\rho(x,0)=0$. Starting at
$x$, we follow $X_z$ for time $-\sqrt\tau$ to the point with coordinate
$Y=Y(x,h)$. Substituting $cD(x,y)=s(y)-s(x)+G(s(x),s(y))$
in \eqref{eq:gen} and using \eqref{eq:flow}, we obtain
\begin{equation}\label{eq:endpoints}
 -D_1(x,Y)=\rho(x,h),\qquad D_2(x,Y)=\rho(Y,h),
\end{equation}
where $D_i=\partial_i D$. The identities in \eqref{eq:endpoints} hold to all orders at $h=0$.

At $y=Y$ the function $y\mapsto D(x,y)-\int_x^y\rho(v,h)\dd v$
is stationary. The term in $\partial_hY$ vanishes upon differentiation
of the critical value. Differentiating \eqref{eq:rho} at fixed $x$
and using the travel time $-\sqrt\tau$, we find
\[
 -c\,\partial_h\rho(x,h)\dd x=\tau'(h)\frac{\dd s}{z_\sigma},
 \qquad \int_{s(x)}^{s(Y)}\frac{\dd s}{z_\sigma}=-\sqrt\tau .
\]
Hence
\[
 \frac{\mathrm d}{\mathrm d h}\left(D(x,Y)-\int_x^Y\rho(v,h)\dd v\right)
 =-\int_x^Y\partial_h\rho(v,h)\dd v
 =-\frac{\sqrt\tau\,\tau'(h)}{c}=-\frac{h^2}{4}.
\]
After integration from zero,
\begin{equation}\label{eq:critical}
 D(x,Y)-\int_x^Y\rho(v,h)\dd v=-h^3/12 .
\end{equation}

\emph{From lengths to the action.}
Put $r=1/q$, $F(r)=\sum_{j\ge1}a_jr^{2j}$ and $\eta=\sqrt\tau$.
On a winding-one orbit the level is constant to all orders in $r$,
and the time for a full circuit is $\mathcal J'(\tau)=-q\eta$
\cite[proof of Theorem~(5.15)]{MM}.
By \eqref{eq:critical} the difference between the chord length and the
integral of $\sigma_\tau\dd s$ along its arc is $ch^3/12=2\eta^3/3$.
Thus, as formal series in $r$,
\begin{equation}\label{eq:conversion}
 \eta=-r\mathcal J'(\eta^2),\qquad
 P-F(r)=\mathcal J(\eta^2)+\frac{2\eta^3}{3r}.
\end{equation}
We differentiate the formula for $P-F(r)$ in \eqref{eq:conversion}.
The coefficient of $\eta'$ vanishes since $\mathcal J'(\eta^2)=-\eta/r$.
Thus
\[
 \eta^3=\tfrac32 r^2F'(r),\qquad
 \mathcal J(\eta^2)=P-F(r)-rF'(r).
\]
The change of parameter is invertible since $\eta=-I_1r+O(r^3)$
and $I_1<0$. In particular, $a_1=-I_1^3/3$. With the usual sign
convention for Mather's $\beta$-function,
\[
 \beta(1/q)=-T_q/q\sim -Pr+rF(r),\qquad r=1/q .
\]
For the first few coefficients see \cite[Theorem~1 and Remark~5]{Sor}.

\subsection{The coefficients of the level graph}
Put $l=Y-x=O(h)$. By \eqref{eq:cubic} and \eqref{eq:endpoints},
$\rho(x,h)=l^2/8+O(h^4)$. Since $\partial_x\rho=O(h^2)$, the left
side of \eqref{eq:critical} is $-l^3/12+O(h^4)$. Thus $l=h+O(h^2)$.
By evenness of $\rho$ the cubic term in $l^2$ must be zero, so
$l=h+O(h^3)$. In particular,
\[
 1-\sigma_\tau(s)=\tfrac12\kappa(s)^{2/3}\tau+O(\tau^2),\qquad
 z(s,\sigma)=2\kappa(s)^{-2/3}(1-\sigma)+O((1-\sigma)^2).
\]
In particular $I_1=-Tc_0/2$ by \eqref{eq:action}. Put
\begin{equation}\label{eq:bt}
 Y=x+h(1+t),\qquad \rho=h^2(1/8+b),\qquad b,t=O(h^2).
\end{equation}
Integrating $\sigma_\tau s_x=s_x-c\rho$ over one period, we find
\[
 \mathcal J(\tau)=P-Tch^2\big(1/8+\av b\big).
\]
Write $[h^n]$ for the coefficient of $h^n$. By
\eqref{eq:normalization} and \eqref{eq:rho},
\begin{equation}\label{eq:I}
 I_j=-Tc\,4^j j!\,c^{-2j/3}\bar b_{2j-2}\quad(j\ge2),
 \qquad \bar b_n=[h^n]\av b .
\end{equation}
For $j=m+3$, the ratio $j!/m!$ is polynomial in $m$.
By \eqref{eq:I}, condition \eqref{eq:growth} is therefore equivalent to
\begin{equation}\label{eq:target}
 |\bar b_{2m+4}|\le C^{m+1}(m!)^2\qquad(m\ge0).
\end{equation}

\subsection{The recursion}
For the moment regard $t$ as independent of $h$ and set
\begin{equation}\label{eq:R}
 R(x,t,h)=h^{-3}D(x,x+h(1+t))-(1+t)^3/24,\qquad R_j=[t^j]R .
\end{equation}
By \eqref{eq:cubic}, $R_j=O(h^2)$. Substituting \eqref{eq:bt}
in \eqref{eq:critical} and dividing by $h^3$, we obtain
\begin{equation}\label{eq:stationary}
 \frac{t^2}{8}+\frac{t^3}{24}+R(x,t,h)
             -\int_0^{1+t}b(x+hv,h)\dd v=0 .
\end{equation}
At $t=t(x,h)$ the derivative with respect to $t$ in
\eqref{eq:stationary} vanishes by \eqref{eq:endpoints}. With
\begin{equation}\label{eq:average}
 b_+(x,h)=b(x+h,h),\qquad (A_h b)(x,h)=\int_0^1 b(x+hv,h)\dd v ,
\end{equation}
the expansions of \eqref{eq:stationary} and its $t$-derivative are
\begin{align}
 A_h b&=\sum_{j\ge0}R_jt^j+\frac{t^2}{8}+\frac{t^3}{24}
      -\sum_{j\ge0}\frac{t^{j+1}}{(j+1)!}(h\partial_x)^j b_+,
 \label{eq:b}\\
 t&=4b_+-4\sum_{j\ge0}(j+1)R_{j+1}t^j-\frac{t^2}{2}
      +4\sum_{j\ge1}\frac{t^j}{j!}(h\partial_x)^j b_+ .
 \label{eq:t}
\end{align}
Since $A_0$ is the identity and $b,t=O(h^2)$, at each order in $h$
we can solve first for $b$ in \eqref{eq:b} and then for $t$ in
\eqref{eq:t}.

\section{Uniform estimates for the coefficients}\label{sec:estimates}

Primes now refer to $x$. Put
\begin{equation}\label{eq:weights}
 U=u',\qquad V=u'',\qquad E=\e^{2u},\qquad
 w(U)=1,\quad w(V)=w(E)=2 .
\end{equation}
Weights are additive under multiplication. For a product of weight $w$
we factor out $h^w$ before estimating its Fourier multiplier.

\subsection{The chord expansion}
For the rescaling in \eqref{eq:defD} put
\[
 L=1+t,\qquad H(y)=u(x+hLy)-u(x),\qquad \lambda=h\e^{u(x)}.
\]
Factoring out the speed and tangent direction at $x$, we can write
\begin{equation}\label{eq:chord}
 \frac{D(x,x+hL)}{h^3}
 =\frac{L}{\lambda^2}\left(F_0-\sqrt{F_\lambda F_{-\lambda}}\right),
 \quad
 F_\lambda=\int_0^1\exp\!\left(-2H(y)+\ii\lambda L
                   \int_0^y\e^{H(v)}\dd v\right)\dd y .
\end{equation}
For the chord integral in \eqref{eq:chord} see \cite[(5.8)]{O}.
Since $F_0-\sqrt{F_\lambda F_{-\lambda}}$ is even in $\lambda$ and
zero at $\lambda=0$, the quotient in \eqref{eq:chord} is analytic
near $(H,\lambda^2,t)=0$ in $C[0,1]\times\mathbb C^2$, with the
square root taken near $1$. At $H=\lambda=0$ its value is $L^3/24$.

By \eqref{eq:cubic}, the coefficient of $h$ in \eqref{eq:chord}
is zero for every $U(x)$. Since $H(y)=hLyU(x)+O(h^2)$, the linear
part in $H$ at $\lambda=0$ vanishes on $y\mapsto y$. In the linear
part we may therefore replace $H(y)$ by
\[
 H(y)-hLyU(x)=(hL)^2\int_0^y(y-v)V(x+hLv)\dd v .
\]
Elsewhere we use $H(y)=hL\int_0^yU(x+hLv)\dd v$ and $\lambda^2=h^2E(x)$.

Every term of $R_j$ in \eqref{eq:R} is of weight $w\ge2$ by
\eqref{eq:weights}. The only possible monomials are $V$ and products
of $U$'s and $E$'s. In Fourier variables, after
division by $h^w$, the multiplier is entire in the variables $hk_i$
for input frequencies $k_i$. For fixed $j,w$ the sum of the absolute
multiplier bounds is at most
\begin{equation}\label{eq:local}
 C^{w+j+1}\qquad\text{on}\quad \sum_i|hk_i|\le 2T .
\end{equation}
By Cauchy's estimate and polarization the multilinear Taylor
coefficients of \eqref{eq:chord} are bounded exponentially in degree.
On a small circle in $t$ the bound for translations is
$\prod_i\e^{2|hk_i|}\le\e^{4T}$, with a further factor $C^{j+1}$ for
$[t^j]$.

\subsection{Inverting the average}
By successive substitution in \eqref{eq:b}--\eqref{eq:t}, the terms of
weight $w$ in $\bar b_n$, $2\le w\le n$, are of the form
\begin{equation}\label{eq:mult}
 \sum_{k_1+\cdots+k_\ell=0} \mathfrak m(k_1,\ldots,k_\ell)
               \prod_{i=1}^\ell\wh f_i(k_i),
 \qquad f_i\in\{U,V,E\},\quad \ell\le w .
\end{equation}
Write $d=n-w$ and $S=\sum_{k_i>0}k_i=\sum_{k_i<0}|k_i|$.
For any subset of the frequencies, the absolute value of their sum
is at most $S$.

\begin{lemma}\label{lem:poles}
Each multiplier in \eqref{eq:mult} is a homogeneous polynomial of degree
$d$ in the frequencies. For fixed $n,w$,
\begin{equation}\label{eq:poles}
 |\mathfrak m(k_1,\ldots,k_\ell)|
 \le C_{\mathfrak m}(S/T)^d(n+1)^{\max\{w-3,0\}},
 \qquad \sum_{\mathfrak m} C_{\mathfrak m}\le C^w ,
\end{equation}
with the sum over all terms of weight $w$ and $0^0=1$.
\end{lemma}

\begin{proof}
On a Fourier mode of frequency $K$, the multipliers of $A_h$
in \eqref{eq:average} and of $A_h^{-1}$ are respectively
\begin{equation}\label{eq:inverse}
 \int_0^1\e^{\ii hKv}\dd v=\frac{\e^{\ii hK}-1}{\ii hK},
 \qquad g(hK)=\frac{\ii hK}{\e^{\ii hK}-1},\qquad g(0)=1.
\end{equation}
At each substitution $K$ is a sum over a subset of the input
frequencies. In computing $\bar b_n$ we take the mean, so the
outermost multiplier in \eqref{eq:inverse} is $g(0)=1$.

We count the other inversions on an ordered rooted tree. At each
vertex choose one monomial from \eqref{eq:b} or \eqref{eq:t},
with a child for each occurrence of $b$ or $t$. Mark the $r$ vertices
containing an $R_j$. We suppress the unary vertices corresponding
to $4b_+$ in \eqref{eq:t}. No inversion is needed at a $4b_+$ vertex,
and no two are consecutive. The unmarked vertices left in the tree
all have at least two children, so their number is at most $r-1$,
since all leaves are marked. At the root $K=0$.
Since each $R_j$ is of weight at least two, there are at most
$2r-2\le w-2$ nonconstant factors of $g$.

Even before suppression, the number of vertices is $O(r)$.
By the usual parenthesis encoding there are at most $C^r$ ordered
trees with $O(r)$ vertices. For a fixed number of children there
are boundedly many choices of monomial in \eqref{eq:b}--\eqref{eq:t}. The sum of the
subscripts of the $R_j$ is at most the number of edges plus $r$,
and there are at most $2^w$ ordered allocations of the weight.
On $|h|S\le T$ the translations $\e^{\ii hK}$ and divided powers
$(\ii hK)^j/j!$ are uniformly bounded. Also
$\prod(j+1)\le 2^{O(r)}$ for the coefficients in \eqref{eq:t}.
Thus, apart from $h^w$ and the factors $g$, the total bound is
$C^w$ by \eqref{eq:local}. After division by $h^w$ the dependence
on $h$ is through the $hk_i$ alone. Hence the coefficient of $h^d$
is homogeneous of degree $d$.

If $S=0$ and $d>0$, then $\mathfrak m=0$. Suppose $S>0$.
If $w\le3$, there is only one mark and no factor of $g$ remains.
Cauchy's formula on $|h|=T/S$ suffices. For $w\ge4$ we move the
circle slightly inward to avoid the simple poles of $g$ at $\pm T$.
With $h=(T/S)(1-1/(n+1))\e^{\ii\theta}$, uniformly for $|K|\le S$,
\begin{equation}\label{eq:angle}
 |g(hK)|\le
 \frac{C}{(n+1)^{-1}+\dist(\theta,\pi\Z)} .
\end{equation}
For $|K|\le S/2$ the function $g(hK)$ is bounded. For $|K|>S/2$,
the distance from $hK$ to the nearer pole is bounded below by a
constant times $(n+1)^{-1}+\dist(\theta,\pi\Z)$. Applying
\eqref{eq:angle} to at most $w-2$ factors, we bound the angular
integral in Cauchy's formula by
\[
 C^w\int_0^{\pi/2}\big((n+1)^{-1}+\theta\big)^{-(w-2)}\dd\theta
 \le C_1^w(n+1)^{w-3}.
\]
We obtain \eqref{eq:poles} since $|h|^{-d}\le\e(S/T)^d$.
\end{proof}

\subsection{The leading term}
In $\bar b_{2m+4}$ we separate the terms consisting of two $V$'s
or two $U$'s and no other factors. Write $\mathcal R_m$ for the
sum of the remaining terms.

\begin{lemma}\label{lem:leading}
For $m\ge0$, with $\zeta$ the Riemann zeta function,
\begin{equation}\label{eq:leading}
 \bar b_{2m+4}=-\beta_m\norm{V^{(m)}}_2^2+\mathcal R_m,\qquad
 \beta_m=\frac{36(2m+9)\zeta(2m+8)}{T^{2m+8}}
 \asymp (m+1)T^{-2m}.
\end{equation}
\end{lemma}

\begin{proof}
By Lemma~\ref{lem:poles} the contribution of the pairs $U,U$ and
$V,V$ at $k,-k$ is a constant multiple of $k^{2m+4}|\wh u(k)|^2$.
To compute the constant, put $j=m+3$. In our normalization
\begin{equation}\label{eq:vig}
 I_j=\frac{(2j+3)j!\,\zeta(2j+2)}{\pi^{2j+2}}
      \int_{\partial\Omega}\kappa^{-4j/3}
           (\partial_s^{j-1}\kappa)^2\dd s
       +\int_{\partial\Omega}P_j\dd s ,
\end{equation}
where $P_j$ is a polynomial in $\kappa^{\pm1/3}$ and the derivatives
of $\kappa$ through order $j-2$. For \eqref{eq:vig} see Vig
\cite[Theorem~1.3]{V}. The required caustics exist by Lazutkin's
theorem \cite[Theorem~1]{L}.

We evaluate \eqref{eq:vig} on the curves defined by
\eqref{eq:coordinates} with
\begin{equation}\label{eq:mode}
 c=1,\qquad
 u(x)=\epsilon\cos(kx)-\log\av{\exp(\epsilon\cos(kx))},\qquad
 k\in\Z,\quad k\ge2 .
\end{equation}
The speed is $T/k$-periodic. Since the turning angle per period is
$T/k$, the $k$ displacements are rotations of one another with sum zero.
For small $\epsilon$ the resulting closed curve is strictly convex.

Consider the coefficient of $\epsilon^2 k^{2m+4}$. For a term
in \eqref{eq:mult} with $e$ factors $E$, the degree in $k$ is at most
$d+w-2e=2m+4-2e$. Thus $e=0$. Since $U$ and $V$ are
linear in $\epsilon$, exactly two factors occur. A mixed pair $U,V$ is impossible,
since $V$ occurs alone in its $R_j$ monomial and there is no
monomial of weight one.

For \eqref{eq:mode}, $\kappa=\e^{3u}$ and
$\partial_s=\e^{2u}\partial_x$ by \eqref{eq:speed}. In \eqref{eq:vig}
the coefficients of $\epsilon^2$ are
\[
 [\epsilon^2]\int_{\partial\Omega}\kappa^{-4j/3}
  (\partial_s^{j-1}\kappa)^2\dd s=\frac{9T}2 k^{2j-2},\qquad
 [\epsilon^2]\int_{\partial\Omega}P_j\dd s=O(k^{2j-4}).
\]
Since $[\epsilon^2]\norm{V^{(m)}}_2^2=k^{2j-2}/2$, we find from
\eqref{eq:I} and \eqref{eq:vig} that the constant is
$-9(2j+3)\zeta(2j+2)/(4^j\pi^{2j+2})=-\beta_m$. Summing over $k$
by Parseval's identity, we obtain \eqref{eq:leading}.
\end{proof}

\section{The factorial bound}\label{sec:factorial}

Put
\[
 X_j=\norm{V^{(j)}}_2,\qquad M_j=\frac{j!}{(j+1)^3}.
\]
Fix $A\ge1+X_0$. The constants in Lemma~\ref{lem:remainder} may depend
on $A$ and $\norm u_{C^2}$, but are independent of $m$ and $B$.

\begin{lemma}\label{lem:remainder}
Suppose $m\ge6$ and
\begin{equation}\label{eq:hyp}
 X_j\le A B^j M_j\qquad(0\le j\le m).
\end{equation}
Then for all sufficiently large $B$,
\begin{equation}\label{eq:remainder}
 \frac{|\mathcal R_m|}{(m+1)T^{-2m}A^2 B^{2m}M_m^2}
 \le C B^{-1/2}.
\end{equation}
\end{lemma}

\begin{proof}
For $f=U,E$ we first prove
\begin{equation}\label{eq:primitive}
 \norm{f^{(j)}}_2\le C B^{j-1} M_j\qquad(1\le j\le m+1).
\end{equation}
For $U$, use $U'=V$ and \eqref{eq:hyp}.
By Sobolev embedding,
$\norm{U^{(i)}}_\infty\le C B^iM_i$ for $0\le i\le m$.
For $E$ we use $E'=2UE$ and the inequality
$\sum_{i=0}^j\binom ji M_iM_{j-i}\le C M_j$, obtained by splitting
the sum at $j/2$.
Assume \eqref{eq:primitive} for $E$ through order $j$ with constant $D$.
By the Leibniz rule,
\[
 \norm{E^{(j+1)}}_2\le (C_0+C_1D/B) B^j M_{j+1}.
\]
Only $U^{(j)}E$ is free of derivatives of $E$. It suffices to take $D\ge2C_0$
and $B\ge2C_1$.

For $p=1,2$ put
\[
 N_{p,j}(f)=\left(\sum_{k\in\Z}|k|^{pj}|\wh f(k)|^p\right)^{1/p},
 \qquad N_{2,j}(f)=\norm{f^{(j)}}_2 .
\]
By Cauchy--Schwarz, $N_{1,j}\le C(N_{2,j}+N_{2,j+1})$.
From \eqref{eq:hyp} and \eqref{eq:primitive}, for $0\le j<m$,
\begin{equation}\label{eq:l1}
 N_{1,j}(f)\le C B^{j+\mathbf1_{\{f=V\}}}(j+1)M_j
 \qquad(f=U,V,E).
\end{equation}

We now estimate $\mathcal R_m$ with $n=2m+4$. At weight two the pair
$U,U$ has already been removed. For a single $V$ or $E$ only the
zero frequency is possible and $d>0$. We may therefore assume $w\ge3$.

\emph{Distribution of derivatives.}
When $S>0$ we divide the frequencies in \eqref{eq:mult} into positive
and negative groups, placing zeros in either group. Put
\[
 a=\lfloor d/2\rfloor,\qquad b=d-a,\qquad d=2m+4-w.
\]
Expand $S^a$ over the positive group and $S^b$ over the negative
group by the multinomial theorem. In each group we select a factor
with largest derivative index. Once all other frequencies have been
fixed, the sum of the two selected frequencies is fixed as well.
We apply Cauchy--Schwarz to the two selected factors, using
\eqref{eq:hyp} and \eqref{eq:primitive}, and sum the others by
\eqref{eq:l1}.
Each unselected index is at most $(m+1)/2$. A selected index above $m$
is possible only at $w=3$, where all factors are $U$ or $E$.

For the sum over derivative indices in the positive group, with $p$
factors and $j_1$ maximal,
\begin{equation}\label{eq:sum}
 \sum_{\substack{j_1+\cdots+j_p=a\\ j_i\le j_1}}
 \binom{a}{j_1,\ldots,j_p} M_{j_1}
       \prod_{i=2}^p (j_i+1)M_{j_i}
 \le p^3 M_a\left(\sum_{j\ge0}(j+1)^{-2}\right)^{p-1}.
\end{equation}
After cancellation of the factorials in \eqref{eq:sum}, we use
$(a+1)/(j_1+1)\le p$ and sum $(j_i+1)^{-2}$ for $i\ge2$.
For the negative group \eqref{eq:sum} holds with $b$ in place of
$a$. There are at most $C^w$ choices of signs and selected factors.

\emph{Comparison with the leading term.}
Combining \eqref{eq:poles} and \eqref{eq:sum}, we bound the total
contribution of weight $w$ by
\begin{equation}\label{eq:combine}
 C^w T^{-d}(n+1)^{w-3} M_aM_b\,B^\lambda ,
\end{equation}
where $\lambda$ is the largest exponent of $B$ from
\eqref{eq:hyp}, \eqref{eq:primitive} and \eqref{eq:l1}. We use the bound
\begin{equation}\label{eq:factorials}
 M_a M_b\le C^w M_m^2(m+1)^{4-w}.
\end{equation}
For $w=3$, it suffices that $M_{m+1}/M_m\le m+1$. For $w\ge4$,
$a,b\le m$ and $2m-a-b=w-4$. We apply $m!/j!\ge(m/\e)^{m-j}$
with $j=a,b$.
The ratio $(m+1)^6/((a+1)(b+1))^3$ is bounded for $w\le m$
and at most $C^w$ otherwise. Substituting \eqref{eq:factorials} in
\eqref{eq:combine} and using $T^{2m-d}=T^{w-4}$, we obtain the bound
\begin{equation}\label{eq:weightbound}
 C^w (m+1)T^{-2m}M_m^2 B^\lambda .
\end{equation}
The power of $m+1$ in \eqref{eq:weightbound} is the same as in
the coefficient $\beta_m$ in \eqref{eq:leading}.

To estimate $\lambda$, let $v$ be the largest number of $V$'s in
a term of weight $w$ in $\mathcal R_m$. By \eqref{eq:l1}, the exponent
for an unselected factor is at most $j+\mathbf1_{\{f=V\}}$.
For a selected factor with $j>0$ the bound is one less, by \eqref{eq:hyp}
and \eqref{eq:primitive}. For $d\ge2$ both selected indices are positive.
Hence
\[
 \lambda-2m\le d+v-2-2m=2-w+v\le -w/6 .
\]
At weight three $v=0$. At weight four the pair $V,V$ is excluded
from $\mathcal R_m$, so $v\le1$. For $w\ge5$, $v\le\lfloor w/2\rfloor$.
For $d\le1$, $\lambda-2m\le4-w/2\le-w/6$ since $w\ge2m+3$.

If $S=0$ only $w=n$ is possible, with bound $C^n$ before normalization
and $C_1^nB^{-2m}$ afterwards. Summing \eqref{eq:weightbound} with
$\lambda\le2m-w/6$ and including $S=0$, we bound the left side of
\eqref{eq:remainder} by
\[
 \sum_{w=3}^{2m+4}C^wB^{-w/6}\le
 \frac{C^3 B^{-1/2}}{1-C B^{-1/6}},
\]
as required for large $B$.
\end{proof}

\begin{proof}[Proof of Theorem~\ref{thm:growth}]
Suppose first that $u$ is real analytic. By Cauchy's estimates we can
choose $A,B$ so that \eqref{eq:hyp} holds at every order. From
\eqref{eq:leading} and \eqref{eq:remainder} we deduce \eqref{eq:target}
for $m\ge6$. Enlarging the constant to include $m<6$, we obtain
\eqref{eq:growth}.

Conversely, assume \eqref{eq:target}. Fix $A\ge1+X_0$ and write
\[
 \mathcal N_m(B)=(m+1)T^{-2m}A^2B^{2m}M_m^2 .
\]
By Lemma~\ref{lem:leading}, for some $\delta>0$ we have
$\beta_m\ge\delta(m+1)T^{-2m}$ for every $m$. From \eqref{eq:target},
\[
 \frac{|\bar b_{2m+4}|}{\mathcal N_m(B)}
 \le C_1(m+1)^5\left(\frac{C_1T^2}{B^2}\right)^m .
\]
With $C$ from \eqref{eq:remainder}, we choose $B$ so
large that for all $m\ge6$ and all $B'\ge B$,
\begin{equation}\label{eq:small}
 \frac{|\bar b_{2m+4}|}{\mathcal N_m(B')}
       +C (B')^{-1/2}<\delta .
\end{equation}
Enlarging $B$ if necessary, we arrange that \eqref{eq:hyp} holds for $m=5$.

Suppose $m$ is the first index with $X_m>A B^m M_m$. We replace
$B$ by
\[
 B_*=\left(\frac{X_m}{A M_m}\right)^{1/m}>B .
\]
Now $X_j\le A B_*^j M_j$ for $j<m$ and $X_m=A B_*^m M_m$.
Thus \eqref{eq:hyp} holds with $B_*$. By \eqref{eq:leading},
\eqref{eq:remainder} and \eqref{eq:small} with $B'=B_*$,
\[
 \delta\le\frac{\beta_m X_m^2}{\mathcal N_m(B_*)}
 \le\frac{|\bar b_{2m+4}|+|\mathcal R_m|}{\mathcal N_m(B_*)}<\delta .
\]
Thus $X_j\le AB^jM_j$ for every $j$.
Since $V=u''$, we conclude by Sobolev embedding that
$\norm{u^{(j)}}_\infty\le C_2^{j+1}j!$. Hence $u$ is real analytic
by Taylor's theorem, and so is $\partial\Omega$.
\end{proof}

\subsection*{Declaration of competing interest}
The author declares that he has no known competing financial interests in this paper.

\subsection*{Data availability}
No data were used for the research described in the article.

\subsection*{AI use} ChatGPT 6 was used for preliminary proof development,
proofreading, and language editing. The authors have independently verified all mathematical
derivations, proofs, and results, and have confirmed their correctness and validity. The authors
take full responsibility for the content of this article.


\begin{thebibliography}{99}

\bibitem{AM}
K.~G.~Andersson and R.~B.~Melrose,
\DOI{10.1007/BF01403048}{The propagation of singularities along gliding rays},
Invent. Math. \textbf{41} (1977), 197--232.

\bibitem{HZ}
H.~Hezari and S.~Zelditch,
\DOI{10.4007/annals.2022.196.3.4}{One can hear the shape of ellipses of
small eccentricity}, Ann. of Math. (2) \textbf{196} (2022), 1083--1134.

\bibitem{KV}
I.~Koval and A.~Vig,
\emph{Silent orbits and cancellations in the wave trace}, Anal. PDE,
to appear. \href{https://arxiv.org/abs/2408.09238v2}{arXiv:2408.09238v2}, 27 October 2026.

\bibitem{L}
V.~F.~Lazutkin,
\DOI{10.1070/IM1973v007n01ABEH001932}{The existence of caustics for a
billiard problem in a convex domain}, Math. USSR-Izv. \textbf{7} (1973),
185--214.

\bibitem{MRT}
P.~Mart\'in, R.~Ram\'irez-Ros and A.~Tamarit-Sariol,
\DOI{10.1080/10586458.2015.1076361}{Exponentially small asymptotic
formulas for the length spectrum in some billiard tables},
Exp. Math. \textbf{25} (2016), 416--440.

\bibitem{MM}
S.~Marvizi and R.~Melrose,
\DOI{10.4310/jdg/1214437138}{Spectral invariants of convex planar regions},
J. Differential Geom. \textbf{17} (1982), 475--502.

\bibitem{O}
OpenAI,
\href{https://github.com/openai/math/tree/main/preprints/Rigidity-of-Smooth-Billiards-with-a-Continuous-Caustic-Collar-September-24-2026}{\emph{Rigidity of smooth billiards with a continuous caustic collar}},
preprint, 24 September 2026.

\bibitem{Pop}
G.~Popov,
\DOI{10.1007/BF02099782}{Invariants of the length spectrum and spectral
invariants of planar convex domains}, Comm. Math. Phys. \textbf{161}
(1994), 335--364.

\bibitem{Sor}
A.~Sorrentino,
\DOI{10.3934/dcds.2015.35.5055}{Computing Mather's $\beta$-function
for Birkhoff billiards}, Discrete Contin. Dyn. Syst. \textbf{35} (2015),
5055--5082. \href{https://arxiv.org/abs/1309.1008}{arXiv:1309.1008}.

\bibitem{VW}
A.~Vig,
\DOI{10.4171/JST/440}{The wave trace and Birkhoff billiards},
J. Spectr. Theory \textbf{12} (2022), 877--938.

\bibitem{V}
A.~Vig, \emph{Compactness of marked length isospectral sets of Birkhoff
billiard tables}, Forum Math. Pi, to appear.
\href{https://arxiv.org/abs/2310.05426v3}{arXiv:2310.05426v3},
2 July 2026.

\bibitem{Y83}
Y.~Yomdin,
\DOI{10.1007/BF01456957}{The geometry of critical and near-critical values
of differentiable mappings}, Math. Ann. \textbf{264} (1983), 495--515.

\bibitem{YC}
Y.~Yomdin and G.~Comte,
\DOI{10.1007/b94624}{Tame geometry with application in smooth analysis},
Lecture Notes in Math., vol.~1834, Springer, Berlin, 2004.

\bibitem{Z04}
S.~Zelditch,
\DOI{10.4310/SDG.2004.v9.n1.a12}{The inverse spectral problem},
with an appendix by J.~Sj\"ostrand and M.~Zworski, Surv. Differ. Geom.
\textbf{9} (2004), 401--467.

\bibitem{Z}
S.~Zelditch,
\DOI{10.4310/ICCM.2014.v2.n2.a1}{Survey on the inverse spectral problem},
Notices of the ICCM \textbf{2} (2014), no.~2, 1--20.
\end{thebibliography}
\end{document}